\documentclass[11pt,reqno,a4paper]{amsart}

\usepackage[margin = 0.9in]{geometry}

\usepackage{fourier}
\usepackage{amssymb}
\usepackage[hidelinks]{hyperref}

\numberwithin{equation}{section}

\newtheorem{theorem}{Theorem}[section]
\newtheorem{proposition}[theorem]{Proposition}
\newtheorem{lemma}[theorem]{Lemma}
\newtheorem{corollary}[theorem]{Corollary}

\newcommand{\R}{\mathbb R}
\newcommand{\E}{\mathbb E}
\newcommand{\dist}{d_{\mathrm{BM}}}
\newcommand{\op}{\mathrm{op}}
\DeclareMathOperator{\tr}{tr}
\DeclareMathOperator{\diag}{diag}

\title[Gaussian normalization and duality]{Gaussian Normalization of Duality Maps \\
 and the Distance to the Dual}
\author{Omer Friedland}
\address{Institut de Math\'ematiques de Jussieu, Sorbonne Universit\'e,
4 place Jussieu, 75005 Paris, France}
\email{omer.friedland@imj-prg.fr}
\date{}

\hypersetup{
 pdftitle = {Gaussian Normalization of Duality Maps and the Distance to the Dual},
 pdfauthor = {Omer Friedland}
}

\begin{document}

\begin{abstract}
We find a position in which two functions of a standard Gaussian
vector satisfy a pointwise duality relation and have prescribed
linear terms in their Hermite expansions. In the corresponding
coordinates a prescribed convex combination of the two functions
equals the Gaussian vector itself. The prescribed linear terms
involve a matrix weight that may depend continuously on the position.
We prove uniqueness in the unweighted case and a two-sided trace
estimate for general weights. For a
strict convex combination, equality in the upper bound characterizes
the quadratic duality map of an inner product norm. On a family of
self-dual spaces we determine how the product of Gaussian means
depends on the combination. At one endpoint it attains the
unrestricted minimum, while at the midpoint it is larger by a factor
of order $\sqrt{\log n}$.
As an application, we prove that every real $n$-dimensional normed
space $X$ satisfies $\dist(X,X^*)\lesssim D\log(eD)\log^2(en)$,
where $D = \dist(X,\ell_2^n)$. This gives the sharp exponent $1/2$
for the maximal Banach--Mazur distance to the dual.
\end{abstract}

\maketitle

\section{Introduction}

Let $X = (\R^n,\|\cdot\|)$ and denote the dual norm under the
Euclidean pairing by $\|\cdot\|_*$. Let $g$ be a standard Gaussian
vector in $\R^n$. For a square-integrable vector $z = z(g)$, put
$$
\widehat z = \E[z(g)g^T].
$$
Then $\widehat z g$ is the best linear approximation to $z$ in
Euclidean mean square.

Consider the classical $\ell$-position of $X^*$
\cite{Lewis,Tikhomirov}. Up to scale, it is obtained by maximizing
$\log|\det C|-\E\|Cg\|_*^2/2$ over invertible matrices $C$.
Set $y = Cg$ and let $x = \nabla\phi(y)$, where
$\phi(y) = \|y\|_*^2/2$. The first variation gives
$$
\widehat y^T\widehat x = C^T\widehat x = I .
$$
Indeed, the gradient exists almost surely and has at most linear
growth. See \cite[Lemma~14]{Tikhomirov} for the smooth case.

Can we replace $I$ by a prescribed positive definite matrix $A$?
Can we also allow both $x$ and $y$ to depend nonlinearly on $g$?
We seek best linear approximations $Bg$ and $Cg$ of $x$ and $y$,
respectively, where
$$
B = RA^\theta,\quad C = R^{-1}A^{1-\theta},\quad 0\le\theta\le1 .
$$
Here $R$ is the positive definite matrix we seek. Thus $B^TC = A$
even when $R$ and $A$ do not commute. In the coordinates
$u = B^{-1}x$ and $v = C^{-1}y$, we prescribe a convex combination
of $u$ and $v$ to equal $g$. We want the best linear approximation
to each of them to be $g$.

In the application to dual distance, $A$ depends on $R$.
Let $O$ be Haar distributed on the orthogonal group of a subspace
of dimension $m$. For $r>0$, the entries of $rO$ and its inverse
have respective root mean squares
$$
\frac{r}{\sqrt m}\quad\text{ and}\quad\frac{1}{r\sqrt m}.
$$
Their product is $1/m$. The weight $I/m$ would contribute one
to the trace on this subspace. The comparison in
Section~\ref{sec:distance} only requires $A$ to dominate $I/m$
there. The difficulty is that we form the subspaces by grouping
eigenspaces of the unknown matrix $R$.

\subsection{The normalization theorem}

All spaces are real. We write $|\cdot|$ for the Euclidean norm and
$\|\cdot\|_{\op}$ for the corresponding operator norm. Positive
definite matrices are understood to be symmetric. We use $\preceq$
for the positive semidefinite order and $\partial$ for the convex
subdifferential.

\begin{theorem}[Simultaneous normalization] \label{normalization}
Let $R\mapsto A(R)$ be a continuous map from the positive definite
matrices to themselves, with $A(R)$ and $A(R)^{-1}$ uniformly bounded.
Fix $1\le s<\infty$, $0\le\theta\le1$ and $\eta\ge0$. Put
$\phi(y) = \|y\|_*^s/s$. For each $R\succ0$, let $A = A(R)$,
$B = RA^\theta$ and $C = R^{-1}A^{1-\theta}$. The equations
\begin{align} \label{graph}
x = Bu,\quad y = Cv,\quad x\in\partial\phi(y),\quad
v+\eta u = (1+\eta)g
\end{align}
determine square-integrable vectors uniquely almost surely.
There exists $R\succ0$ for which
\begin{align} \label{coefficients}
\widehat u = \widehat v = I,
\quad\text{ equivalently}\quad
\widehat x = B,\quad \widehat y = C .
\end{align}
For $A\equiv I$ the position is unique. For every admissible weight,
each such position satisfies
\begin{align} \label{trace}
\E\|y\|_*^s = \tr A-\eta\,\E|A^{1/2}(u-g)|^2
> \frac23\tr A .
\end{align}
\end{theorem}

For $s = 1$, $x$ maximizes $\langle z,y\rangle$ over the unit
ball $B_X$ of $X$. At $s = 2$, we have
$\|x\|^2 = \|y\|_*^2 = \langle x,y\rangle$.
For $\eta = 0$ we prescribe $v = g$, and for $\eta = 1$ we prescribe
the midpoint of $u$ and $v$.

Write $U = \widehat u$.
A fixed point argument matches the covariances of $\widehat x g$ and
$Bg$, so $UU^T = I$. Convexity and Gaussian invariance give
$AU\succeq0$. Hence $AU$ is the positive square root of
$AUU^TA = A^2$, which forces $U = I$. Now \eqref{graph} gives
$\widehat v = I$.

At such a position,
$$
u = g+d,\quad v = g-\eta d,\quad \widehat d = 0 .
$$
The remainder $d$ is odd, so its Hermite expansion starts in
degree at least three. This accounts for the factor $1/3$ in the
bound on the deficit $\tr A-\E\|y\|_*^s$. The same estimate in
each direction gives uniqueness when $A\equiv I$.

\begin{corollary}[Equality in the upper trace bound]
Suppose $\eta>0$ and \eqref{coefficients} holds.
Then $\E\|y\|_*^s = \tr A$ if and only if $s = 2$ and $X$ is Euclidean.
\end{corollary}

\begin{proof}
Equality forces $u = v = g$ almost surely. By homogeneity,
$\|Cg\|_*^s = \langle Bg,Cg\rangle = g^TAg$ almost surely and
hence everywhere by continuity. Comparing degrees gives $s = 2$,
and $C$ is invertible. Conversely, for $s = 2$ and an inner product
norm, \eqref{graph} is linear, so \eqref{coefficients} gives
$u = v = g$.
\end{proof}

Existence for $s = 1$, $\eta = 0$ and $A = I$ follows from the
proof of Proposition~4.2 of Banaszczyk, Litvak, Pajor and Szarek
\cite{BLPS}, as we explain in Section~\ref{special}. A related use
of a fixed point appears in Milman and Yifrach
\cite[Proposition~3.2]{MY}. For two circled convex bodies $K_0,K_1$
in $\mathbb C^n$ and $0\le t<1$, they choose $T\succ0$ so that the
complex interpolation body $[TK_0,K_1]_t$ is in $\ell$-position.
In Theorem~\ref{normalization} we keep the norm fixed and prescribe
both linear terms with a weight that may vary with $R$.

\subsection{Gaussian means and dual distance}

For $T:\ell_2^n\to X$ write
$\ell_X(T) = (\E\|Tg\|^2)^{1/2}$. We use $\lesssim$ and $\asymp$ for
comparison up to absolute constants. All logarithms are natural.
Let $D = \dist(X,\ell_2^n)$, where $\dist$ denotes the Banach--Mazur
distance.

When $\eta = 0$, only $x$ needs to be projected onto the linear
functions of $g$. For $s = 2$ and $\theta = 1/2$, Pisier's Gaussian
projection estimate and Theorem~\ref{normalization} give
\begin{align} \label{intro-means}
\ell_X(RA^{1/2})\lesssim\log(eD)\sqrt{\tr A},
\quad \ell_{X^*}(R^{-1}A^{1/2}) = \sqrt{\tr A}.
\end{align}
Duality and Cauchy--Schwarz give the lower bound $\tr A$ for the
product. For $A = I$ this recovers the classical $MM^*$ estimate of
Figiel--Tomczak-Jaegermann and Pisier
\cite{Pisier,AS}.

How does the choice of the Gaussian combination in \eqref{graph}
affect the product of Gaussian means? For $A = I$ and $s = 2$,
write $R_\eta$ for the unique position in Theorem~\ref{normalization}.
On the self-dual spaces of Theorem~\ref{separation}, $R_0$ minimizes
$\ell_X(R)\ell_{X^*}(R^{-1})$ over all $R\succ0$. The minimum has
order $n\sqrt{\log n}$. For each fixed $\eta>0$, the product at
$R_\eta$ has order $n\log n$, with constants depending on $\eta$. By \eqref{transition}, even
$\eta = 1/\log n$ leaves a diverging gap, whereas $\eta = n^{-c}$
recovers the optimal order for every fixed $c>0$.

For spaces $E,F$ of the same dimension, recall that
$$
\dist(E,F) = \inf_{T:E\to F}\|T\|_{E\to F}\|T^{-1}\|_{F\to E},
$$
where $T$ ranges over linear isomorphisms. Factoring through
Euclidean space gives $\dist(X,X^*)\le D^2$. Bourgain and Milman
\cite{BM} proved the estimate
$$
\dist(X,X^*)\lesssim D^{5/3}\log^6(1+n)
\lesssim n^{5/6}\log^6(1+n).
$$
Lassak and Szarek \cite[eq.~(88) and Problem~53]{LS} ask whether
this estimate is optimal up to logarithmic factors. The following
consequence of \eqref{intro-means} answers the first part of their
question in the negative for origin-symmetric bodies.

\begin{theorem}[Distance to the dual] \label{distance}
If $\dim X = n$ and $D = \dist(X,\ell_2^n)$, then
$$
\dist(X,X^*)\lesssim D\log(eD)\log^2(en)
\lesssim \sqrt n\,\log^3(en).
$$
Consequently $\sup_{\dim X = n}\dist(X,X^*) = n^{1/2+o(1)}$.
\end{theorem}

Following Bourgain and Milman \cite{BM}, we use independent rotations
on mutually orthogonal subspaces. We first construct a continuous
weight $A(R)$ and apply Theorem~\ref{normalization}. Only then do we
group the eigenspaces of $R$ into blocks. Thus the spectral projections
onto the blocks need not depend continuously on $R$.

\section{Proof of simultaneous normalization} \label{sec:proof}

Throughout the proof write
$$
U = \widehat u,\quad V = \widehat v,\quad P = \widehat x = BU.
$$

\subsection{The duality relation}

Fix $R\succ0$. For $s>1$ the convex conjugate of $\phi$ is
$\phi^*(x) = \|x\|^{s'}/s'$, where $s' = s/(s-1)$. For $s = 1$
it is zero on $B_X$ and $+\infty$ elsewhere. Both formulas follow
by first maximizing over a sphere of the dual norm.

Consider the convex function
\begin{align} \label{maximize}
\Phi_R(z) = \max_t\left\{\langle Az,t\rangle
-\frac{\phi^*(Bt)+\eta\langle At,t\rangle/2}{1+\eta}\right\}.
\end{align}
A maximum exists since the objective tends to $-\infty$ as
$|t|\to\infty$ for $s>1$, and the feasible set is compact for $s = 1$.
At $z = g$, the optimality condition for a maximizer $u$ is
$$
B^Ty = A((1+\eta)g-\eta u),\quad y\in\partial\phi^*(Bu).
$$
Since $B^TC = A$, this is equivalent to \eqref{graph}. For $\eta>0$
strict concavity gives uniqueness. For $\eta = 0$, $y = Cg$ has a density,
so $x = \nabla\phi(Cg)$ almost surely.

The subgradient equality gives
\begin{align} \label{energy}
\langle u,Av\rangle = \langle x,y\rangle = \|y\|_*^s,\quad
\begin{cases}
\|x\| = \|y\|_*^{s-1},&s>1, \\
\|x\|\le1,&s = 1 .
\end{cases}
\end{align}
Indeed, testing on scalar multiples of $y$ gives the pairing,
and the formula for $\phi^*$ gives the norm of $x$. In particular,
$\langle u,Av\rangle\ge0$. Choose $0<a\le1\le b$ such that
$aI\preceq A(R)\preceq bI$ for all $R$. Squaring the $A$-norm
of $v+\eta u$ in \eqref{graph} gives
\begin{align} \label{growth}
|A^{1/2}v|\le(1+\eta)|A^{1/2}g|,\quad
|Ry| = |A^{1-\theta}v|\le (1+\eta)b|g|/\sqrt a .
\end{align}
Here $\|A^{1/2-\theta}\|_{\op}\le\sqrt{b/a}$.

On compact subsets of the positive definite cone,
\eqref{energy} and \eqref{growth} bound all four vectors by a constant
times $1+|g|+|g|^{s-1}$. If $R$ varies along a sequence with positive
definite limit, every limit point of the solutions satisfies the
limiting equations by closedness of the subdifferential graph.
For $\eta>0$ this also proves continuity in $g$. For $\eta = 0$
discard the union of the exceptional null sets for the sequence
and its limit. In either case uniqueness gives almost sure convergence,
so the coefficients depend continuously on $R$ by dominated convergence.

\subsection{Positivity}

By \eqref{maximize}, $Au\in\partial\Phi_R(g)$. For every orthogonal
matrix $O$, Gaussian invariance and convexity give
$$
0 = \E[\Phi_R(Og)-\Phi_R(g)]
\ge \E\langle Au,(O-I)g\rangle = \tr((O-I)^TAU).
$$
Taking $O = e^{tK}$ and differentiating the right side at its
maximum $t = 0$ for every skew-symmetric $K$ shows that $AU$ is
symmetric. Taking $O = I-2ee^T$ for a unit vector $e$ gives
$\langle AUe,e\rangle\ge0$. Thus
\begin{align} \label{positive}
AU\succeq0 .
\end{align}

\subsection{The fixed point} \label{fixed}

Fix $0<\delta\le1$. Given $R$, let $T$ be the positive definite
solution of
\begin{align} \label{regularization}
T A^{2\theta}T = PP^T+\delta^2 I .
\end{align}
It is unique and continuous in $R$ by the formula
$$
T = A^{-\theta}
\big[A^\theta(PP^T+\delta^2 I)A^\theta\big]^{1/2}A^{-\theta}.
$$
Since $a^2I\preceq A^{2\theta}\preceq b^2I$, we have
$$
T\succeq(\delta/b)I,\quad
\|T\|_{\op}\le a^{-1}(\|P\|_{\op}+\delta).
$$
For $R\succeq(\delta/b)I$, \eqref{growth} bounds $|y|$ by a constant
depending on $a,b,\eta,\delta$ times $|g|$. Hence \eqref{energy} and
equivalence of norms give a uniform bound on
$\|P\|_{\op}\le(\E|x|^2)^{1/2}$ for such $R$.
Thus $R\mapsto T$ maps the compact convex set
$\{R:(\delta/b)I\preceq R\preceq MI\}$ into itself for sufficiently
large $M$. Brouwer's theorem gives a fixed point.

At this point $BB^T = PP^T+\delta^2 I$, whence
\begin{align} \label{contraction}
UU^T\preceq I,\quad V = (1+\eta)I-\eta U,\quad
|Vh|\ge |h|\quad(h\in\R^n).
\end{align}
Since $U$ is a contraction, $\tr(AU)\le\tr A$. Hence \eqref{energy} gives
$$
\E\|y\|_*^s = (1+\eta)\tr(AU)-\eta\,\E|A^{1/2}u|^2
\le (1+\eta)\tr A .
$$
This bounds $P$ uniformly as $\delta\downarrow0$. Indeed, for $s>1$
and $|e| = 1$, H\"older's inequality gives
$$
\|Pe\|\le(\E\|x\|^{s'})^{1/s'}(\E|\langle g,e\rangle|^s)^{1/s},
\quad \E\|x\|^{s'} = \E\|y\|_*^s .
$$
For $s = 1$ use $\|x\|\le1$. Thus the fixed points $R$ are bounded.

For a unit eigenvector $e$ of $R$ with eigenvalue $r$, put
$\xi = \langle Ry,e\rangle$. By \eqref{contraction},
$\widehat{Ry} = A^{1-\theta}V$ has least singular value at least $a$.
Thus for some $h = \langle g,f\rangle$ with $|f| = 1$, H\"older gives
$$
a\le\E[\xi h]\le(\E|\xi|)^{1/2}(\E\xi^2)^{1/4}3^{1/4}.
$$
Here $\E|\xi|\le r\E|y|$, and both $\E|y|$ and $\E\xi^2$ are
uniformly bounded by the preceding estimates and \eqref{growth}.
Thus the fixed points stay bounded away from singular matrices.

Pass to a convergent subsequence as $\delta\downarrow0$.
At the limit, continuity and \eqref{regularization}
give $BB^T = PP^T$, hence $UU^T = I$. By \eqref{positive},
$$
(AU)^2 = (AU)(AU)^T = A^2 .
$$
Uniqueness of the positive square root gives $AU = A$, hence $U = I$.
Now \eqref{graph} gives $V = I$, proving existence.

\subsection{The nonlinear remainder}

Under \eqref{coefficients}, write $u = g+d$, $v = g-\eta d$.
Since $\widehat d = 0$, averaging \eqref{energy} gives the identity
in \eqref{trace}. The inequality is clear for $\eta = 0$. Assume $\eta>0$.

For an odd Lipschitz function $f$ with $\E[f(g)g] = 0$, the Hermite
expansion gives
$$
\E|\nabla f|^2 = \sum_\alpha |\alpha|(\E[fH_\alpha])^2
\ge 3\E f^2 .
$$
All terms of degree below three vanish. The identity follows from Parseval
and Gaussian integration by parts in the orthonormal Hermite basis,
$$
\E[H_\alpha\partial_j f] = \sqrt{\alpha_j+1}\,\E[H_{\alpha+e_j}f] .
$$

For two inputs, monotonicity of $\partial\phi$ gives
$$
0\le\langle\Delta x,\Delta y\rangle
=\langle\Delta u,A\Delta v\rangle
=(1+\eta)\langle\Delta u,A\Delta g\rangle-\eta|A^{1/2}\Delta u|^2 .
$$
Hence $u$ is Lipschitz and, by uniqueness, odd. Write $J = Dd(g)$,
which exists almost everywhere. Gaussian integration by parts gives
$\E J = \widehat d = 0$. For a unit vector $e$, apply monotonicity
at $g+te$ and $g$, divide by $t^2$ and let $t\to0$. Taking expectations gives
$$
0\le\E\langle e+Je,A(e-\eta Je)\rangle
=\langle Ae,e\rangle-\eta\,\E|A^{1/2}Je|^2 .
$$
Summing over an orthonormal basis and using the Hermite estimate
on each component of $A^{1/2}d$ gives $3\eta\,\E|A^{1/2}d|^2\le\tr A$. Equality would
force $A^{1/2}d$ to have only Hermite terms of degree three. A globally
Lipschitz polynomial is affine, so $d = 0$, contradicting $\tr A>0$.

For $A = I$, $u = \nabla\Phi_R$ by \eqref{maximize}. Thus $J$ is
symmetric almost everywhere by commutation of weak derivatives.
Applying the Hermite estimate to $\langle d,e\rangle$ gives
\begin{align} \label{direction}
3\eta\,\E\langle d,e\rangle^2
\le\eta\,\E|Je|^2\le1\quad (|e| = 1).
\end{align}

\subsection{Uniqueness in the unweighted case}

Let $A\equiv I$ and let $R,S$ satisfy \eqref{coefficients}.
Write $R^{-1}S = HO$ with $H\succ0$ and $O$ orthogonal.
Use $g$ as input for $R$ and $O^Tg$ for $S$. Denote the responses
for $S$ by $O^Tu',O^Tv'$. Since $S = RHO$ and
$S^{-1} = S^{-T} = R^{-1}H^{-1}O$,
the two pairs on the graph of $\partial\phi$ are
$$
(Ru,R^{-1}v),\qquad (RHu',R^{-1}H^{-1}v').
$$
By orthogonal invariance, $u' = g+d'$, $v' = g-\eta d'$ with
$\widehat{d'} = 0$, and \eqref{direction} holds for $d'$ when
$\eta>0$.

In an orthonormal eigenbasis of $H$, with eigenvalues $\lambda_i$,
monotonicity and orthogonality to the linear functions give
\begin{align*}
0&\le\E\langle u-Hu',v-H^{-1}v'\rangle \\
&=-\eta\,\E|d-d'|^2
-\sum_i(\lambda_i+\lambda_i^{-1}-2)(1-\eta\,\E d_i d'_i).
\end{align*}
By \eqref{direction} and Cauchy--Schwarz,
$\eta\,|\E d_i d'_i|\le1/3$, trivially also for $\eta = 0$.
Hence every $\lambda_i = 1$. Thus $S^2 = R^2$ and $S = R$.
This proves Theorem~\ref{normalization}. \qed

\subsection{A variational characterization}

Fix $R$, and hence $A,B,C$. Put $F(S) = \E\Phi_R(Sg)$.
Since $\Phi_R$ is convex and differentiable almost everywhere,
\eqref{maximize} gives
$$
DF(I)[K] = \E\langle Au,Kg\rangle = \tr(K^TAU).
$$
The subgradient inequalities at $g$ and $(I+tK)g$, together with
\eqref{energy} and \eqref{growth}, bound the difference quotients
by an integrable function of polynomial growth for $|t|\le1$.

\begin{proposition} \label{variational}
The position $R$ satisfies \eqref{coefficients} if and only if $I$
minimizes
$$
S\longmapsto \E\Phi_R(Sg)-\tr(A\log S),\quad S\succ0 .
$$
In this case the minimizer is unique.
\end{proposition}

\begin{proof}
If $U = I$, convexity gives
$$
F(S)-F(I)\ge DF(I)[S-I] = \tr(A(S-I))\ge\tr(A\log S).
$$
The last inequality is strict for $S\ne I$, since then
$S-I-\log S$ is positive semidefinite and nonzero, and $A\succ0$.
Conversely, if $I$ minimizes the functional, then $\tr(K(AU-A)) = 0$
for every symmetric $K$. By \eqref{positive} this gives $AU = A$,
as required.
\end{proof}

Proposition~\ref{variational} concerns $S$ for fixed $R$. For $A = I$ and
$\eta = 0$, conjugacy gives $\Phi_R(z) = \phi(Cz)$ and the penalty
is $\log\det S$. Writing $C^{-1}J = SO$ with $S\succ0$ and $O$
orthogonal, we see by Gaussian invariance that \eqref{coefficients}
holds precisely when $C = R^{-1}$ maximizes
$$
J\longmapsto\log|\det J|-\frac1s\E\|Jg\|_*^s
$$
over invertible $J$. In this case uniqueness on the positive
definite cone also follows from strict concavity.

Thus $C$ minimizes $\E\|Jg\|_*^s$ for $|\det J| = \det C$.
For $s = 1$ this is the classical minimal mean width position of
$C^TB_X$ \cite{GM}. Indeed $\|Cg\|_*$ is its support function at $g$,
and the Gaussian average is proportional to the spherical average.
For $s = 2$, we recover the $\ell$-position of $X^*$.
Indeed, $\ell_{X^*}(C)^2 = n$ by \eqref{trace}, so $C/\sqrt n$
maximizes $|\det J|$ subject to $\ell_{X^*}(J)\le1$.

\section{Weighted Gaussian estimates}

For square-integrable $z = z(g)$, Pisier's projection estimate
\cite[Theorem~7.7]{AS} gives
\begin{align} \label{projection}
\ell_X(\widehat z)\lesssim\log(eD)(\E\|z\|^2)^{1/2}.
\end{align}

\begin{corollary}[Weighted gradient estimate] \label{gradient}
Let $\eta = 0$ in Theorem~\ref{normalization}. At every position
satisfying \eqref{coefficients},
\begin{align} \label{gradient-coefficient}
\E[\nabla\phi(Cg)g^T] = B,\qquad \E\|Cg\|_*^s = \tr A .
\end{align}
For $1\le s\le2$ we also have
$$
\ell_X(B)\lesssim\log(eD)(\tr A)^{1-1/s}.
$$
In particular, at $s = 2$,
$$
\tr A\le \ell_X(B)\ell_{X^*}(C)\lesssim\log(eD)\tr A .
$$
\end{corollary}

\begin{proof}
Here $v = g$ and $x = \nabla\phi(Cg)$ almost surely, giving
\eqref{gradient-coefficient} by \eqref{coefficients} and \eqref{trace}.
For $1<s\le2$, \eqref{energy} and $2(s-1)\le s$ give
$(\E\|x\|^2)^{1/2}\le(\E\|Cg\|_*^s)^{1-1/s}$. For $s = 1$ use
$\|x\|\le1$. Now apply \eqref{projection} to $x$.
The lower bound follows from $\E\langle Bg,Cg\rangle = \tr A$.
\end{proof}

\subsection{Special cases} \label{special}

For $s = 1$ and $\theta = \eta = 0$, the support point $x$ of $B_X$
in direction $R^{-1}Ag$ satisfies $\widehat x = R$.

For $A = I$ this is implicit in \cite[proof of Proposition~4.2]{BLPS}.
For the symmetric body $B_X$, the authors apply Lewis's lemma
\cite[Lemma~4.6]{BLPS} to obtain an invertible $T$ and a function
$f$ with $\|f(g)\|\le1$ almost surely,
$\widehat f = T$ and $\E\|T^{-T}g\|_*\le n$. Hence
$$
n = \tr(T^{-1}\widehat f)
= \E\langle f(g),T^{-T}g\rangle
\le \E\|T^{-T}g\|_*\le n .
$$
Equality implies that $f(g)$ is a support point in direction
$T^{-T}g$ almost surely. Write $T = RO$ with $R\succ0$ and $O$
orthogonal. Then $x(g) = f(O^Tg)$ is a support point in direction
$R^{-1}g$ and $\widehat x = TO^T = R$.

For $s = 2$, $\theta = 1$ and $\eta = 0$, set $S = R^{-1}$. Then
\eqref{gradient-coefficient} gives
$$
\frac{S\,\E[\nabla\phi(Sg)g^T]}{\ell_{X^*}(S)^2}
= \frac{A}{\tr A}.
$$

For $s>1$ and $\eta>0$,
interchanging $x,y$ and $u,v$ in \eqref{graph} replaces $X$ by $X^*$,
$R$ by $R^{-1}$ and $(s,\theta,\eta)$ by
$(s',1-\theta,1/\eta)$. Indeed $y\in\partial\phi^*(x)$, and
$u+\eta^{-1}v = (1+\eta^{-1})g$. The new weight at $R^{-1}$ is
$A(R)$, and \eqref{coefficients} is unchanged.

The choice $s = 2$, $\theta = 1/2$, $\eta = 1$ is fixed by this
interchange. Put
$z = A^{1/2}g$, $a = A^{1/2}u/2$ and $b = A^{1/2}v/2$.
By \eqref{graph} and homogeneity, $a+b = z$ and
$b\in\partial(\frac12\|R\,\cdot\|^2)(a)$. Moreau's
decomposition \cite{Moreau} gives
$$
a = \arg\min_t\big\{\frac12\|Rt\|^2+\frac12|z-t|^2\big\},
\quad b = z-a .
$$
Theorem~\ref{normalization} chooses $R$ so that
$\widehat a = \widehat b = A^{1/2}/2$.

\subsection{Bounds on the weight}

Neither uniform bound in Theorem~\ref{normalization} can simply be
omitted. For $X = \R$ with its usual norm, $s = \theta = 1$ and
$\eta = 0$, we have $x = \operatorname{sgn} g$. Thus the equation for
the scalar $r>0$ is $rA(r) = \E|g| = \sqrt{2/\pi}$. It has no solution
for $A(r) = 1/(2+2r)$ or for $A(r) = 1+1/r$.

Choose coordinates in which
\begin{align} \label{coordinates}
D^{-1}|z|\le\|z\|\le|z|,\quad |z|\le\|z\|_*\le D|z|.
\end{align}
Such coordinates exist by compactness, after normalizing a minimizing
sequence of isomorphisms $T:X\to\ell_2^n$ by $\|T^{-1}\| = 1$.

For $n^{-1}I\preceq A\preceq I$, $s\le2$ and $\eta\le1$, it
suffices to define $A$ on $(4n^4)^{-1}I\preceq R\preceq Dn^{3/2}I$.
Indeed, extend $A$ by composing it with the nearest point projection
onto this interval in Hilbert--Schmidt norm. At a solution,
$\|R\|_{\op}\le n\|\widehat x\|_{\op}\le nD(\E\|x\|^2)^{1/2}
\le Dn^{3/2}$ by \eqref{energy} and \eqref{trace}.
For the lower bound use the estimate for $\xi$ in Section~\ref{fixed}
with $a = 1/n$, $\E|\xi|\le rn$ and $(\E\xi^2)^{1/2}\le2n$.

For a singular weight exact normalization can fail. Take
$X = \ell_2^n$, $s = 1$, $\theta = \eta = 0$ and a constant nonzero
singular $A\succeq0$. Then $x = R^{-1}Ag/|R^{-1}Ag|$ lies almost
surely in the proper subspace $\operatorname{im}(R^{-1}A)$, so
$\widehat x$ cannot equal $R$. We still have the following estimates.

\begin{proposition}
Let $\delta = n^{-1/2}$ and let $A$ be a continuous function on
$\{\delta I\preceq R\preceq(D+\delta)I\}$ with values in the
positive semidefinite matrices. Some $R$ in this interval satisfies
$$
\ell_X(R)\lesssim\log(eD),\quad
\E\|R^{-1}A(R)g\|_*\le\tr A(R).
$$
\end{proposition}

\begin{proof}
First suppose $A(R)\succ0$. Take $s = 1$ and $\theta = \eta = 0$,
so $x = \nabla\phi(R^{-1}Ag)$ and $\|x\|\le1$. Then $P = \widehat x$
is continuous as in Section~\ref{sec:proof}, and $\|P\|_{\op}\le D$.
Thus $R\mapsto(PP^T+\delta^2 I)^{1/2}$ preserves the stated interval.
At a fixed point, $U = R^{-1}P$ is a contraction, so
$$
\E\|R^{-1}Ag\|_* = \E\langle x,R^{-1}Ag\rangle
= \tr(AU)\le\tr A .
$$
Since $Rg$ has the law of $Pg+\delta g'$ for an independent standard
Gaussian $g'$, we have $\ell_X(R)\le\ell_X(P)+1$. Apply
\eqref{projection}. Finally replace $A$ by $A+\epsilon I$ and pass
to a convergent subsequence of positions as $\epsilon\downarrow0$.
\end{proof}

\section{Separation on a self-dual space}

Let $n = 2m$, $m\ge2$, and write $z = (z_1,z_2)\in\R^m\oplus\R^m$.
Consider the dual pair
\begin{align} \label{example}
\|x\|^2 = \frac{\|x_1\|_1^2}{m}+\|x_2\|_\infty^2,\quad
\|y\|_*^2 = m\|y_1\|_\infty^2+\|y_2\|_1^2 .
\end{align}
Let $S$ exchange the two blocks. Then $S/\sqrt m$ is an isometry
from $X$ onto $X^*$. For $A = I$ and $s = 2$, let $R_\eta$ be the
unique position given by Theorem~\ref{normalization}. Put
$$
W(R) = \ell_X(R)\ell_{X^*}(R^{-1}),\quad
\alpha = \E\|h\|_\infty^2,\quad \beta = \E\|h\|_1^2,\qquad
h\sim N(0,I_m).
$$

\begin{theorem} \label{separation}
For the norms in \eqref{example},
$$
\min_{R\succ0}W(R) = W(R_0) = 2\sqrt{\alpha\beta}
\asymp m\sqrt{\log(em)} .
$$
The minimizers are precisely the positive multiples of $R_0$.
For $\eta>0$ we have $W(R_\eta) = W(R_{1/\eta})$, and uniformly
for $0<\eta\le1$,
\begin{align} \label{transition}
W(R_\eta)\asymp\frac{m\log(em)}
{\sqrt{\log\big(e\min\{m,\eta^{-1}\}\big)}} .
\end{align}
\end{theorem}

\begin{proof}
Write $L = \log(em)$. We use $\beta = m+2m(m-1)/\pi$ and
$\alpha\asymp L$. The first identity follows by expansion.
For the upper bound on $\alpha$, integrate the union bound
$\mathbb P(\|h\|_\infty>t)\le 2m e^{-t^2/2}$ above
$t = \sqrt{2\log(2m)}$. The lower bound follows by independence at
$t = \sqrt{\log(em)}$, since integration over $[t,t+1/t]$ gives
$\mathbb P(h_1>t)\gtrsim t^{-1}e^{-t^2/2}$ for $t\ge1$.

\paragraph{Symmetry.}
Conjugation by signed permutations within the two blocks preserves
\eqref{graph} and \eqref{coefficients} after the same change of
Gaussian coordinates. By uniqueness,
$$
R_\eta = \diag(r_\eta I_m,b_\eta I_m).
$$
For $\eta>0$, combine the duality in Section~\ref{special} with
the isometry $S/\sqrt m$. Explicitly, the vectors
$$
(x',y') = (\sqrt m\,Sy,Sx/\sqrt m),\quad
(u',v',g') = (Sv,Su,Sg)
$$
satisfy \eqref{graph} and \eqref{coefficients} with parameter
$1/\eta$ and matrix $\sqrt m\,S R_\eta^{-1}S$.
Thus $R_{1/\eta} = \sqrt m\,S R_\eta^{-1}S$, so
$b_\eta = \sqrt m/r_{1/\eta}$ and $W(R_\eta) = W(R_{1/\eta})$.

\paragraph{The minimum.}
For a matrix $R = \diag(rI_m,bI_m)$, direct calculation gives
\begin{align} \label{product}
W(R) = \sqrt m\,\alpha\,\frac br
+\frac{\beta}{\sqrt m}\,\frac rb .
\end{align}
At $\eta = 0$, $y = R_0^{-1}g$. On each block,
$\E\langle x_i,y_i\rangle = \E\langle u_i,g_i\rangle = m$.
Applying Euler's identity to the two terms in $\|y\|_*^2/2$ gives
$m\alpha/r_0^2 = \beta/b_0^2 = m$. Thus
$r_0 = \sqrt\alpha$ and $b_0 = \sqrt{\beta/m}$.
By \eqref{product}, the minimum among such matrices is
$2\sqrt{\alpha\beta}$, attained precisely at $cR_0$, $c>0$.

For arbitrary $R\succ0$, average $R$ and $R^{-1}$ under conjugation
by the same signed permutations. Denote the two averages by $P,Q$.
By convexity and invariance,
$$
W(R)\ge\ell_X(P)\ell_{X^*}(Q).
$$
On each block the product of the diagonal values of $P$ and $Q$ is
at least one, by Cauchy--Schwarz applied to the tuples
$(R^{1/2}e_j)_j$ and $(R^{-1/2}e_j)_j$ over that block.
Equality requires $Re_j$ to be the same scalar multiple of $e_j$
throughout the block. Thus $Q\succeq P^{-1}$, and
$\ell_{X^*}(Q)\ge\ell_{X^*}(P^{-1})$, strictly if $Q\ne P^{-1}$
by \eqref{example}. Hence $W(R)\ge W(P)$, strictly unless $R = P$.

\paragraph{Dependence on $\eta$.}
We show that, uniformly for $\eta>0$,
\begin{align} \label{scale}
r_\eta^2\asymp\log\big(e+\min\{m,\eta^{-1}\}\big).
\end{align}
Write $r = r_\eta$. By \eqref{trace}, \eqref{energy} and \eqref{example},
$$
\E\|u_1\|_1^2\le2m^2/r^2,\qquad
\E\|v_1\|_\infty^2\le2r^2 .
$$
Every coordinate of $v$ has second moment at least one by
\eqref{coefficients}, so $r^2\ge1/2$. For $0<\eta\le1$ put
$N = \min\{m,\eta^{-1}\}$ and let $J$ consist of the first
$k = \lfloor N\rfloor$ coordinates. By \eqref{direction},
$\E|(v-g)_J|^2\le k\eta/3\le1/3$. Since $k\ge N/2$,
$$
\log(eN)\lesssim\E\|g_J\|_\infty^2
\le2\E\|v_1\|_\infty^2+2\E|(v-g)_J|^2
\le4r^2+2/3 .
$$
This proves the lower bound in \eqref{scale}.

For the upper bound,
$m = \E\langle u_1,g_1\rangle\le(\alpha\,\E\|u_1\|_1^2)^{1/2}$,
so $r^2\le2\alpha$. To see the dependence on $\eta$, let $z,t$ be
the first coordinates of $u,g$, respectively. By permutation symmetry
$\E|z|\le\sqrt2/r$, and \eqref{direction} gives
$\E z^2\le1+1/(3\eta)$. For $M>0$,
$$
1 = \E[zt]\le M\E|z|+
\big(\E z^2\,\E[t^2\mathbf1_{\{|t|>M\}}]\big)^{1/2}.
$$
Since $\E[t^2e^{t^2/4}] = 2\sqrt2$, taking
$M = C\sqrt{\log(e+\eta^{-1})}$ with $C$ sufficiently large makes
the last term at most $1/2$. Hence $r\lesssim M$, proving \eqref{scale}.

For $0<\eta\le1$, we now have $b_\eta = \sqrt m/r_{1/\eta}\asymp\sqrt m$.
Thus \eqref{product} gives
$W(R_\eta)\asymp m(L/r_\eta+r_\eta)\asymp mL/r_\eta$,
which is \eqref{transition}.
\end{proof}

\section{Distance to the dual} \label{sec:distance}

We first reduce the distance estimate to two Gaussian means. We
then construct the weight needed in Corollary~\ref{gradient}.

\subsection{Orthogonal maps on subspaces}

Use the coordinates in \eqref{coordinates}.
Let $\R^n = \bigoplus_j F_j$ be an orthogonal decomposition with
projections $P_j$ and dimensions $m_j>0$. Let $O_j$ be independent
Haar orthogonal maps on $F_j$, extended by zero on $F_j^\perp$.

\begin{lemma} \label{rotations}
Let $Y$ be a normed space on $\R^n$ and $b = \|I:\ell_2^n\to Y\|$.
For any real $c_j$,
$$
\E\left\|\sum_j c_j O_j\right\|_{Y^*\to Y}
\lesssim b\,\ell_Y\left(\sum_j\frac{|c_j|}{\sqrt{m_j}}P_j\right).
$$
\end{lemma}

\begin{proof}
In each block take a standard Gaussian square matrix $G_j$, with
independent entries and independent blocks. In the polar decomposition
$G_j = O_j|G_j|$, orthogonal invariance gives independence of the
factors, Haar distribution of $O_j$, and $\E|G_j| = \gamma_j I_{F_j}$.

To see that $\gamma_j\gtrsim\sqrt{m_j}$, let $G$ be an $m$-by-$m$
standard Gaussian matrix. Gram--Schmidt gives an orthogonal matrix
$Q$ such that $\tr(Q^TG)$ is the sum of the distances of the columns
to the spans of their predecessors. These distances have the laws
of the lengths of standard Gaussian vectors in dimensions $m,\ldots,1$.
Since $\E|g|\ge\E\|g\|_1/\sqrt k\gtrsim\sqrt k$ in dimension $k$,
$$
\E\tr|G|\ge\E\tr(Q^TG)\gtrsim\sum_{k = 1}^m\sqrt k\gtrsim m^{3/2}.
$$
The first inequality follows from the singular value decomposition.
Since $\E[G_j\mid O_j] = \gamma_j O_j$, conditional Jensen reduces
the claim to bounding the expected norm of $\sum_j(c_j/\gamma_j)G_j$.

Write $H = \sum_j |c_j|P_j/\sqrt{m_j}$ and $K = B_{Y^*}$.
The operator norm is the supremum over $K\times K$ of
$$
Z_{x,y} = \sum_j(c_j/\gamma_j)\langle P_jx,G_jP_jy\rangle .
$$
By independence and the bound on $\gamma_j$,
$$
\E|Z_{x,y}|^2 = \sum_j(c_j/\gamma_j)^2|P_jx|^2|P_jy|^2
\lesssim |Hx|^2|y|^2,
$$
and likewise with $x,y$ interchanged. Since $K\subset bB_2^n$,
bilinearity gives
$$
\E|Z_{x,y}-Z_{x',y'}|^2
\le2\E|Z_{x-x',y}|^2+2\E|Z_{x',y-y'}|^2
\lesssim b^2\big(|H(x-x')|^2+|H(y-y')|^2\big).
$$
Thus the increments are dominated in mean square by those of
$$
Z'_{x,y} = Cb\big(\langle Hg,x\rangle+\langle Hg',y\rangle\big),
$$
for a suitable absolute constant $C$ and independent standard
Gaussian vectors $g,g'$. The Sudakov--Fernique inequality
\cite[Proposition~6.6]{AS} gives
$$
\E\sup_{K\times K} Z\le\E\sup_{K\times K} Z'
= 2Cb\,\E\|Hg\|_Y\le2Cb\,\ell_Y(H).
$$
Apply the finite comparison to increasing finite subsets of $K\times K$
containing the origin and having dense union. The result follows by
continuity and monotone convergence.
\end{proof}

For $r_j>0$, set $T = \sum_j r_jO_j:X^*\to X$. Its inverse is
$T^{-1} = \sum_j r_j^{-1}O_j^T$. Apply Lemma~\ref{rotations} to
$X$ and $X^*$ using \eqref{coordinates}. Since the transposes are
again independent Haar orthogonal maps, we obtain
\begin{align} \label{comparison}
\dist(X,X^*)\lesssim D\,\ell_X(H_+)\,\ell_{X^*}(H_-),\quad
H_\pm = \sum_j\frac{r_j^{\pm1}}{\sqrt{m_j}}P_j .
\end{align}
Indeed, every realization yields an isomorphism $T:X^*\to X$, so
$$
\sqrt{\dist(X,X^*)}\le\E\sqrt{\|T\|\,\|T^{-1}\|}
\le\sqrt{\E\|T\|\,\E\|T^{-1}\|}.
$$

\subsection{Continuous spectral weights}

The product of the two eigenvalues of $H_+$ and $H_-$ on $F_j$
is $1/m_j$. We need a continuous weight that dominates this number
on each block, although the blocks themselves can change discontinuously.

\begin{lemma} \label{weights}
There exists a continuous function $R\mapsto A(R)$ on the positive
definite matrices, scalar on each eigenspace of $R$, with
$$
n^{-1}I\preceq A(R)\preceq I,\quad
\tr A(R)\lesssim L\log(en),\quad
L = 1+\log\big(\|R\|_{\op}\|R^{-1}\|_{\op}\big).
$$
For each $R$, its eigenspaces can be grouped into $O(L)$ nonzero
orthogonal summands $F_j$ such that, writing $m_j = \dim F_j$ and
$r_j = \lambda_{\min}(R|_{F_j})$,
\begin{align} \label{blocks}
r_j I_{F_j}\preceq R|_{F_j}\preceq e^6r_j I_{F_j},\quad
A|_{F_j}\succeq m_j^{-1} I_{F_j}.
\end{align}
\end{lemma}

\begin{proof}
Let $t_i$ be the logarithms of the eigenvalues of $R$, with
multiplicity. Their range has length $L-1$.
Put $\epsilon = 1/(10n)$ and take
a continuous function $\psi:\R\to[0,1]$ equal to one on $[0,1]$
and zero outside $[-\epsilon,2]$. In an eigenbasis of $R$ give $A$
the diagonal entries
$$
a_i = \left(\min\left\{\sum_k\psi(t_i-t_k),
\sum_k\psi(t_k-t_i)\right\}\right)^{-1}.
$$
The two counts lie between $1$ and $n$. The weights are continuous
in the ordered eigenvalues and agree at ties. For any convergent
sequence of matrices, orthogonal diagonalizers have convergent
subsequences. Equality of the weights at ties makes every resulting
limit independent of the diagonalizer, proving continuity.

Partition the range into unit intervals. In an interval containing
$h$ entries in increasing order, the two counts at the $k$th
entry are at least $k$ and $h-k+1$. The sum of the weights there
is at most $2\sum_{k = 1}^h k^{-1}\le2\log(en)$. There are $O(L)$ intervals,
which proves the trace estimate.

Translate a grid of intervals of length six so that every boundary
is more than $\epsilon$ from every $t_i$. Modulo six, the excluded
translations have total length at most $2n\epsilon<6$.
The two counting windows at $t_i$ are contained in
$[t_i-2,t_i+\epsilon]$ and $[t_i-\epsilon,t_i+2]$.
One window lies in the cell, since the farther boundary is at
distance at least $3$ and the nearer one at distance greater than
$\epsilon$. If the cell contains $m$ entries, the corresponding
count is at most $m$, so $a_i\ge1/m$.
The occupied cells give \eqref{blocks}.
\end{proof}

\begin{proof}[Proof of Theorem~\ref{distance}]
Use the coordinates in \eqref{coordinates}. John's theorem
\cite{John} gives $D\le\sqrt n$. Apply Corollary~\ref{gradient}
with $s = 2$, $\theta = 1/2$ and the weight of Lemma~\ref{weights}.
Since $B = \widehat x$, $C = \widehat y$ and
$\E\|x\|^2 = \E\|y\|_*^2 = \tr A$, we have
$$
\|B\|_{\op}\le D\sqrt{\tr A},\quad
\|C\|_{\op}\le\sqrt{\tr A}.
$$
Since $R = BA^{-1/2}$ and $R^{-1} = CA^{-1/2}$, the bounds
$A\succeq n^{-1}I$ and $\tr A\le n$ give
$\|R\|_{\op}\|R^{-1}\|_{\op}\le Dn\tr A\le Dn^2$.
Lemma~\ref{weights} now yields $\tr A\lesssim\log^2(en)$.

Choose the subspaces in \eqref{blocks}. The matrices $H_\pm$, $R$ and $A$
are simultaneously diagonal, and \eqref{blocks} gives
$$
H_+\preceq RA^{1/2},\quad
H_-\preceq e^6R^{-1}A^{1/2}.
$$
These inequalities hold entrywise in the common eigenbasis and
therefore persist after squaring both sides.
For any normed space $Y$, if $JJ^T\preceq KK^T$ then
$\ell_Y(J)\le\ell_Y(K)$ by adding independent Gaussian noise of
covariance $KK^T-JJ^T$ and applying Jensen's inequality.
Thus \eqref{comparison} and \eqref{intro-means} give
\begin{align*}
\dist(X,X^*)&\lesssim D\,\ell_X(RA^{1/2})\ell_{X^*}(R^{-1}A^{1/2}) \\
&\lesssim D\log(eD)\tr A
\lesssim D\log(eD)\log^2(en).
\end{align*}
This also proves the dimension bound.

For the lower bound normalize an isomorphism
$S:\ell_1^n\to\ell_\infty^n$ to have norm one.
All its entries have modulus at most one, so Hadamard's inequality
gives $|\det S|\le n^{n/2}$. The inclusion
$B_\infty^n\subset\|S^{-1}\|\,S B_1^n$ and the volume ratio
$|B_\infty^n|/|B_1^n| = n!$ yield
$$
\|S^{-1}\|\ge (n!)^{1/n}/\sqrt n\ge\sqrt n/e .
$$
Together the bounds give the asserted extremal exponent.
\end{proof}

The factor $\log(eD)$ comes from Pisier's projection estimate.
The two remaining logarithms come from counting spectral intervals
and summing the harmonic series within each interval. Can one
replace the dimension bound in Theorem~\ref{distance} by $C\sqrt n$?
Theorem~\ref{separation} gives no obstruction to such a bound.
The product of Gaussian means depends on $\eta$ even though the
space in that example has distance one to its dual.

\section*{Acknowledgment}

The author used ChatGPT (OpenAI) for exploratory discussions, checking mathematical arguments, and improving the exposition. The author evaluated the suggestions, independently checked the mathematical statements, proofs, and references, and takes full responsibility for the final manuscript.


\begin{thebibliography}{99}

\bibitem{AS}
G. Aubrun and S. J. Szarek,
\emph{Alice and Bob Meet Banach: The Interface of Asymptotic Geometric
Analysis and Quantum Information Theory},
Mathematical Surveys and Monographs 223, American Mathematical
Society, Providence, RI, 2017.

\bibitem{BLPS}
W. Banaszczyk, A. E. Litvak, A. Pajor and S. J. Szarek,
\href{https://case.edu/artsci/math/szarek/TeX/flatness.pdf}{The flatness
theorem for nonsymmetric convex bodies via the local theory of Banach spaces},
\emph{Math. Oper. Res.} \textbf{24} (1999), 728--750.

\bibitem{BM}
J. Bourgain and V. D. Milman,
Distances between normed spaces, their subspaces and quotient spaces,
\emph{Integral Equations Operator Theory} \textbf{9} (1986), 31--46.

\bibitem{GM}
A. A. Giannopoulos and V. D. Milman,
Extremal problems and isotropic positions of convex bodies,
\emph{Israel J. Math.} \textbf{117} (2000), 29--60.

\bibitem{John}
F. John,
Extremum problems with inequalities as subsidiary conditions,
in \emph{Studies and Essays Presented to R. Courant on His 60th Birthday},
Interscience, New York, 1948, 187--204.

\bibitem{LS}
M. Lassak and S. J. Szarek,
Banach--Mazur distance and related methods of comparing convex bodies,
preprint, \href{https://arxiv.org/abs/2611.21947}{arXiv:2611.21947} (2026).

\bibitem{Lewis}
D. R. Lewis,
Ellipsoids defined by Banach ideal norms,
\emph{Mathematika} \textbf{26} (1979), 18--29.

\bibitem{MY}
E. Milman and Y. Yifrach,
\href{https://arxiv.org/abs/1910.06033}{Regular random sections of
convex bodies and the random Quotient-of-Subspace Theorem},
\emph{J. Funct. Anal.} \textbf{281} (2021), 109133.

\bibitem{Moreau}
J.-J. Moreau,
Proximit\'e et dualit\'e dans un espace hilbertien,
\emph{Bull. Soc. Math. France} \textbf{93} (1965), 273--299.

\bibitem{Pisier}
G. Pisier, \emph{The Volume of Convex Bodies and Banach Space Geometry},
Cambridge Tracts in Mathematics 94, Cambridge University Press, 1989.

\bibitem{Tikhomirov}
K. Tikhomirov,
Superconcentration, and randomized Dvoretzky's theorem for spaces
with 1-unconditional bases,
\emph{J. Funct. Anal.} \textbf{274} (2018), 121--151.

\end{thebibliography}
\end{document}